\documentclass[11pt]{amsart}
\usepackage{amssymb}
\usepackage{amsfonts}
\usepackage{amsmath}
\usepackage[utf8]{inputenc}
\usepackage[mathscr]{eucal}
\usepackage{xypic}
\usepackage{graphicx}
\usepackage[english]{babel}
\usepackage{epsfig}
\usepackage{mathrsfs}
\usepackage[all]{xy}
\usepackage{tikz}
\usetikzlibrary{matrix, arrows, plotmarks}
\usepackage{pgfplots}
\def\g{{\rm{g}}}
\def\R{{\rm{R}}}

\newtheorem{theorem}{Theorem}

\newtheorem{corollary}[theorem]{Corollary}
\newtheorem{conjecture}[theorem]{Conjecture}
\newtheorem{lemma}[theorem]{Lemma}
\newtheorem{proposition}[theorem]{Proposition}
\theoremstyle{definition}

\newtheorem{example}[theorem]{Example}
\newtheorem{remark}[theorem]{Remark}
\newtheorem{algorithm}[theorem]{Algorithm}

\def\mod{\textrm{mod}\ }
\def\max{{\rm max}}
\def\min{{\rm min}}
\def\msg{{\rm msg}}

\def\Ap{{\rm{Ap}}}

\def\e{{\rm{e}}}
\def\e{{\rm{e}}}
\def\g{{\rm{g}}}
\def\n{{\rm{n}}}
\def\F{{\rm{F}}}

\def\PF{{\rm{PF}}}

\def\N{{\mathbb N}}
\def\Z{{\mathbb Z}}

\def\F{{\rm F}}

\def\t{{\rm t}}

\begin{document}

\title[Frobenius R-variety]{Frobenius R-variety of the  numerical semigroups contained in a given one}

\author{J. C. Rosales}
\address{Departamento de \'Algebra, Universidad de Granada, E-18071 Granada, Spain}
\email{jrosales@ugr.es}

\author{M. B. Branco}
\address{Departamento de Matemática, Universidade de Évora, 7000 Évora, Portugal}
\email{mbb@uevora.pt}

\author{M. A. Traesel}
\address{Departamento de Matemática, Instituto Federal de São Paulo, Caraguatatuba, SP, Brazil}
\email{marciotraesel@ifsp.edu.br}

\thanks{The first author was partially supported by MTM-2017-84890-P and by Junta de Andalucia group FQM-343. The second author is supported by the project FCT PTDC/MAT/73544/2006). 2010 Mathematics Subject Classification: 20M14, 11D07.}

\begin{abstract}
Let $\bigtriangleup$ be a numerical semigroup and $\R(\bigtriangleup)=\left\{S ~|~ S ~\text{is a numerical semigroup and} ~S\subseteq \bigtriangleup \right\}$. We prove that $\R(\bigtriangleup)$ is  Frobenius R-variety that  can be arranged in a tree rooted in $\bigtriangleup$. We introduce the concepts of  Frobenius  and genus number of $S$ restricted  to $\bigtriangleup$ (respectively $\F_{\bigtriangleup}(S)$ and $\g_{\bigtriangleup}(S)$). We give formulas for $\F_{\bigtriangleup}(S)$, $\g_{\bigtriangleup}(S)$ and generalizations of the Amorós's and Wilf's conjecture. Moreover, we will show that most of the results of irreducibility can be generalized to $\R(\bigtriangleup)$-irreducibility.
\end{abstract}


\maketitle

\section{Introduction}\label{S1}

Let $\Z$ be the set of integers an let $\N$ be the set of nonnegative integers. A numerical semigroup $S$  is a subset of $\N$ closed addition, containing $0$ (i.e. a monoid) and such that $\N\backslash S$ is finite. 

For any finite set $X$,  $\#X$ denotes the cardinal of $X$. Unless otherwise stated, throughout this paper
 $\bigtriangleup$ denotes a numerical semigroup and 
 \[\R(\bigtriangleup):=\left\{S ~|~ S ~\text{is a numerical semigroup and} ~S\subseteq \bigtriangleup \right\}.\]

If $S\in\R(\bigtriangleup)$ and $S\neq \bigtriangleup$, then we denote by $\F_{\bigtriangleup}(S):=\max ( \bigtriangleup\backslash S)$  and $\g_{\bigtriangleup}(S):=\#(\bigtriangleup \backslash S)$  called  the Frobenius number and genus of $S$ restricted to $\bigtriangleup$, respectively. By definition $\F_{\bigtriangleup}(\bigtriangleup)=-1$.

A Frobenius R-variety (see \cite{Rvariedades}) is a non-empty family $\mathcal{F}$ of numerical semigroups that fulfills the following conditions:
\begin{enumerate}
\item  $\mathcal{F}$ has a maximum (with respect to the inclusion order), which we denote by $\bigtriangleup(\mathcal{F})$.
\item If $\left\{S,T\right\}\subseteq \mathcal{F}$, then $S\cap T \in \mathcal{F}$.
\item  If $S\in \mathcal{F}$ and $S\neq \bigtriangleup(\mathcal{F})$  then $S\cup \{ \F_{\bigtriangleup(\mathcal{F})}(S)\}\in  \mathcal{F}$.
\end{enumerate}

In section $2$, we start by seeing that $\R(\bigtriangleup)$ is a Frobenius R-variety which  can be arranged in a tree rooted.  From this,  given a nonnegative integer $g$, we exhibit an algorithmic process to determine the set $\left\{S\in \R(\bigtriangleup)~|~ \g_{\bigtriangleup}(S)=g\right\}$.

We denote by 
\[\alpha (\bigtriangleup, g) := \#\left\{S\in\R(\bigtriangleup) ~|~ \g_{\bigtriangleup}(S)=g \right\}.\]
To determine $\alpha (\N, g)$ is a classic problem that has been widely treated in the literature (see for example  \cite{elizalde}, \cite{kaplan}, \cite {zhao} and \cite {zhai}).
Some of these works are motivated by Amor\'os's conjecture \cite{bras-amoros} which  says that $\alpha (\N, g)\leq \alpha(\N,g+1)$ for a fixed nonnegative integer $g$.  This assumption is still open. In this section, we  generalize the Amor\'os's conjecture in as follows:\\
$\bullet$ Given  $\bigtriangleup$ and $g\in\N$ then  $\alpha (\bigtriangleup, g)\leq \alpha(\bigtriangleup,g+1)$?

Let $\mathcal  X$ be a nonempty subset of $\N$. We  will denote by $\left\langle \mathcal X\right\rangle$ the submonoid of $(\N,+)$ generated by $\mathcal X$, that is, 
\[\left\langle \mathcal X\right\rangle :=\left\{\sum_{i=1}^n \lambda_i\,x_i ~|~ n\in\N\backslash\left\{0\right\}, ~ x_1,\ldots , x_n\in \mathcal X,\text{and} ~ \lambda_1,\ldots, \lambda_n\in \N  \right\}.\]

We can see in  (\cite[Lemma $2.1$]{libro}) that $\left\langle \mathcal X\right\rangle$ is a numerical semigroup if and only if $\gcd(\left\langle \mathcal X\right\rangle )=1$.

If $S=\langle\mathcal X\rangle$ then we say that $\mathcal X$ is a system of generators of $S$. Moreover, if $S\neq \left\langle \mathcal Y\right\rangle$ for all $\mathcal Y \varsubsetneq \mathcal X$, then  we say that $\mathcal X$ is a minimal system of generators of $S$.
It is show in  \cite[Corollary $2.8$]{libro} that, all numerical semigroup admits a unique minimal system of generators, which in addition is finite.  We denoted by $\msg(S)$ the minimal system of generators of $S$ and the embedding dimension of $S$ is  $\e(S)=\#\msg(S)$.

The Frobenius problem consists in finding a formula in terms of the elements in $\msg(S)$ to compute $\F_\N(S)$ and $\g_\N(S)$ (see \cite {alfonsin} for a nice state of art on this problem). This problem was solved by Sylvester in \cite{sylvester1} and \cite{sylvester2} for numerical semigroup with embedding dimension two, but  remains open for the cases  greater than or equal to three. In section $3$ we generalize the Frobenius problem in following way:\\
$\bullet$  Given $\bigtriangleup$, to find formulas in terms of the elements in $\bigtriangleup$ and $\msg(S)$ to compute $\F_{\bigtriangleup}(S)$ and $\g_{\bigtriangleup}(S)$.\\
We will see how this new problem is open for embedding dimension two.

If $S\in \R(\bigtriangleup)$  we denote by $N_{\bigtriangleup}(S)=\left\{x\in S ~|~ \F_{\bigtriangleup}(S)-x\in \bigtriangleup \right\}$,   $\overline{N}_{\bigtriangleup}(S)=\left\{x\in S ~|~ x< \F_{\bigtriangleup}(S)~\text{and}~ \F_{\bigtriangleup}(S)-x\not\in \bigtriangleup \right\}$, $n_{\bigtriangleup}(S)=\#N_{\bigtriangleup}(S)$ and 
$\overline{n}_{\bigtriangleup}(S)=\#\overline{N}_{\bigtriangleup}(S)$.

Let $S\in \R(\bigtriangleup)$ such that $S\neq \bigtriangleup$. An integer $f\in \bigtriangleup\backslash S$ is called a pseudo-Frobenius number of $S$ restricted to $\bigtriangleup$ if $f+S\backslash\{0\}\subseteq S$. We will denote by $\PF_{\bigtriangleup}(S)$ the set of pseudo-Frobenius numbers of $S$ restricted to $\bigtriangleup$
and its carnality is the type of $S$ restricted to $\bigtriangleup$, denoted by $\t_{\bigtriangleup}(S)$.

In section $4$  we show that $x\in \bigtriangleup\backslash S$ if and only if there exists $f\in \PF_{\bigtriangleup}(S)$ such that $f-x\in S$. As a consequence we obtain that the following inequality $\g_{\bigtriangleup}(S)\leq \t_{\bigtriangleup}(S) (\n_{\bigtriangleup}(S)+\overline{\n}_{\bigtriangleup}(S))$ holds.

In \cite{wilf} Wilf conjectured that if $S$ is a numerical semigroup  then $\g_{\N}(S)\leq (\e(S)-1) (n_{\N}(S)+\overline{n}_{\N}(S))$. This question is still widely open and it is  one of the most important problems in numerical semigroups theory. Separately,  this conjecture has been proved in numerous special cases (see for instance \cite{delgado}, \cite{eliahou}, \cite {dobbs}, \cite {kaplan} and \cite {samartano}). In section $4$ we generalize the Wilf's conjecture in following way:\\
$\bullet$ If $S\in\R(\bigtriangleup)$ , then 	$\g_{\bigtriangleup}(S)\leq (\e(S)-1) (n_{\bigtriangleup}(S)+\overline{n}_{\bigtriangleup}(S))$?

A numerical semigroup $S\in \R(\bigtriangleup)$ is $\R(\bigtriangleup)$-irreducible if it cannot be expressed as the intersection of two numerical semigroups of  $\R(\bigtriangleup)$ properly containing it. In section $5$ we see that $S\in\R(\bigtriangleup)$ is  an $\R(\bigtriangleup)$-irreducible numerical semigroup if and only if $\PF_{\bigtriangleup}(S)=\left\{F_{\bigtriangleup}(S)\right\}$ or  $\PF_{\bigtriangleup}(S)=\left\{F_{\bigtriangleup}(S), \frac{F_{\bigtriangleup}(S)}{2}\right\}$. Furthermore, we show that $\PF_{\bigtriangleup}(S)=\left\{F_{\bigtriangleup}(S)\right\}$ (respectively  $\PF_{\bigtriangleup}(S)=\left\{F_{\bigtriangleup}(S), \frac{F_{\bigtriangleup}(S)}{2}\right\}$) if and only if $\g_{\bigtriangleup}(S)=n_{\bigtriangleup}(S)$ (respectively $\g_{\bigtriangleup}(S)=n_{\bigtriangleup}(S)+1$ and $\frac{F_{\bigtriangleup}(S)}{2}\in \bigtriangleup$).


\section{Frobenius R-variety}\label{S2}
Let $\bigtriangleup$ be a numerical semigroup and recall that  $\R(\bigtriangleup)$ denotes the set of all  numerical semigroups contained in $\bigtriangleup$.
 The next result is deduce from  \cite[Lemma $4.35$]{libro}).

\begin{lemma}\label{1}
Let $S$ and $T$ be two numerical semigroups such that $S\subsetneq T$. Then $S\cup \left\{\max. (T\backslash S)\right\}$ is also a numerical semigroup.
\end{lemma}

As a consequence of the previous lemma, we obtain that if $S\in \R(\bigtriangleup)$ and  $S\neq \bigtriangleup$  then $S\cup \{ \F_{\bigtriangleup}(S)\}\in \R(\bigtriangleup)$. From here, we can deduce the following result (this is also a consequence of \cite[Example $2.3$]{Rvariedades}). 

\begin{proposition}\label{2}
If $\bigtriangleup$ is a  numerical  semigroup  then  $\R(\bigtriangleup)$  is a Frobenius R-variety. Furthermore $\bigtriangleup=\max\left(\R(\bigtriangleup)\right)$. 
\end{proposition}

A graph $G$ is a pair $(V ,E)$, where $V$ is a nonempty set  and $E$ is a subset of $\left\{(v,w)\in V\times V ~|~ v\neq w\right\}$.  The elements of $V$ and $E$ are called vertices and edges of $G$, respectively. A path of length $n$ connecting the vertices $u$ and $v$ of $G$ is a sequence of distinct edges of the form $(v_0,v_1)$, $(v_1,v_2)$, $\ldots$,$(v_{n-1},v_n)$ with $v_0 = u$ and $v_n = v$.

A graph $G$ is a tree if there exists a vertex $r$ (known as the root of $G$) such that for every other vertex $v$ of $G$, there exist a unique path connecting $v$ and $r$. If $(u,v)$ is an edge of $G$, then we say that $u$ is a  child of $v$.

We define the graph $G(\R(\bigtriangleup))$ as follows: $\R(\bigtriangleup)$ is its set of vertices
 and  $(S,T)\in\R(\bigtriangleup)\times \R(\bigtriangleup)$ is a edge if $T=S\cup \{ \F_{\bigtriangleup}(S)\}$.

The following result  can be deduced of \cite[Theorem 4.4]{Rvariedades}.

\begin{theorem}\label{3}
The graph $G(\R(\bigtriangleup))$ is a tree rooted in $\bigtriangleup$. Moreover, the set of children of $S$ is equal to  $\left\{S\backslash \{x\} ~|~ x\in \text{msg}(S) ~\text{and}~ x> \F_{\bigtriangleup}(S)\right\}$.
\end{theorem}

In order to recurrently build the tree $G(\R(\bigtriangleup))$, starting from $\bigtriangleup$, it sufficient to compute the children of each vertex of $G(\R(\bigtriangleup))$. However, by applying Theorem \ref{3}, we can build the $G(\R(\langle 2,5\rangle))$. Since $\R(\langle 2,5\rangle)$ has infinite cardinal  it is not possible to build whole tree, thus the hanging points indicate that the process continues. 

\begin{example}\label{4}
We are going to build the $G(\R(\langle 2,5\rangle))$. Thus, we obtain the next diagram, where each vertex is represented by its minimal system of generators as numerical semigroup.

\begin{tikzpicture}[line cap=round,line join=round,>=triangle 45,xscale=0.75,yscale=0.75]
\clip(0,-7) rectangle (17,5);

\draw [<-] (9,1.3) -- (6,0.1);
\draw [<-] (9.3,1.3) -- (12.5,0.2);

\draw [<-] ((5.8,-1) -- (1.7,-3);
\draw [<-] (6,-1) -- (5,-3);
\draw [<-] (6.2,-1) -- (7.5,-3);
\draw [<-] (6.5,-1) -- (10,-3);

\draw [<-] (13,-1) -- (14,-3);

\draw (8.2,2.2) node[anchor=north west] {$\langle 2,5\rangle$};

\draw (5,0) node[anchor=north west] {$\langle 4,5,6,7\rangle$};
\draw (12,0) node[anchor=north west] {$\langle 2,7\rangle$};

\draw (0,-3) node[anchor=north west] {$\langle 5,6,7,8,9\rangle$};
\draw (3.5,-3) node[anchor=north west] {$\langle 4,6,7,9\rangle$};
\draw (6.5,-3) node[anchor=north west] {$\langle 4,5,7\rangle$};
\draw (9,-3) node[anchor=north west] {$\langle 4,5,6\rangle$};
\draw (13.4,-3) node[anchor=north west] {$\langle 2,9\rangle$};

\draw (0,-5) node[anchor=north west] {$........$};
\draw (1.7,-5) node[anchor=north west] {$........$};
\draw (3.4,-5) node[anchor=north west] {$........$};
\draw (7,-5) node[anchor=north west] {$........$};
\draw (10,-5) node[anchor=north west] {$........$};
\draw (13.5,-5) node[anchor=north west] {$........$};

\draw (7,1.5) node[anchor=north west] {$2$};
\draw (10.7,1.5) node[anchor=north west] {$5$};

\draw (2.5,-1.6) node[anchor=north west] {$4$};
\draw (4.8,-1.6) node[anchor=north west] {$5$};
\draw (6.9,-1.6) node[anchor=north west] {$6$};
\draw (8.5,-1.6) node[anchor=north west] {$7$};
\draw (13.8,-1.6) node[anchor=north west] {$7$};
\end{tikzpicture}
\end{example}

The number that appears on either side of the edges is the
element that we remove from the semigroup to obtain its child.  Note that, this number becomes the Frobenius number  of the new child restricted to $\langle 2,5\rangle$.

Let $G$ be a rooted tree and $v$ one of its vertices. We define the depth of the vertex $v$ as the length of the path that connects $v$ to the root of $G$, denoted by $d(v)$. If $k\in\N$, we denote by 
 \[N(G,k):=\left\{v ~|~ d(v)=k\right\}.\]

The next result is easy to prove.
\begin{proposition}\label{5}
 If $k\in\N$ then the following conditions hold.
\begin{enumerate}
\item $N(G(\R(\bigtriangleup)),k)=\left\{S\in \R(\bigtriangleup) ~|~ \g_{\bigtriangleup}(S)=k\right\}$. 
\item $N(G(\R(\bigtriangleup)),k+1)=\left\{S\in \R(\bigtriangleup) ~|~  S ~\text{is a child of an element in} ~N(G(\R(\bigtriangleup),k)) \right\}$.
\end{enumerate}
\end{proposition}

The following  algorithm compute all the
elements  in $\R(\bigtriangleup)$  of a given genus  restricted.

\begin{algorithm}\label{6}\mbox{}\par
\textsc{Input}: $g$ nonnegative integer.\par
\textsc{Output}:  The set $\left\{S\in \R(\bigtriangleup) ~|~ \g_{\bigtriangleup}(S)=g\right\}$
\begin{enumerate}
\item $A=\left\{\bigtriangleup\right\}$, $i=0$.
\item If $i=g$ then return $A$. 
\item For each $S\in A$  compute the set $B_S=\left\{x\in \mathrm{msg}(S) ~|~ x>F_{\bigtriangleup}(S) \right\}$.
\item $A:= \bigcup_{S\in A}\left\{ S\backslash\{x\} ~|~ x \in B_S\right\}$, $i=i+1$ and go to step $2$.
\end{enumerate}
\end{algorithm}

\begin{example}\label{7}
Suppose that $\bigtriangleup=\langle 2,5\rangle$. Let us compute the set $\left\{S\in \R(\bigtriangleup) ~|~ \g_{\bigtriangleup}(S)=3\right\}$ using Algorithm \ref{6}.

\begin{enumerate}
\item Start $\bigtriangleup=\langle 2,5\rangle$, $i=0$.
\item  the first loop constructs $B_{\langle 2,5\rangle}=\left\{2,5\right\}$ 
then  $A=\left\{\langle 4,5,6,7\rangle, \langle 2,7\rangle\right\}$, $i=1$.
\item the second loop constructs $B_{\langle 4,5,6,7\rangle}=\left\{4,5,6,7\right\}$,  $B_{\langle 2,7\rangle}=\left\{7\right\}$
then  $A=\left\{\langle 5,6,7,8,9\rangle, \langle 4,6,7,9\rangle, \langle 4,5,7\rangle,  \langle 4,5,6\rangle,  \langle 2,9\rangle\right\}$, $i=2$.

\item  the third loop constructs $B_{\langle 5,6,7,8,9\rangle}=\left\{5,6,7,8,9\right\}$,  $B_{\langle 4,6,7,9\rangle}=\left\{6,7,9\right\}$, $B_{\langle 4,5,7\rangle}=\left\{7\right\}$, $B_{\langle 4,5,6\rangle}=\emptyset$, $B_{\langle 2,9\rangle}=\left\{9\right\}$ then $A=\{\langle 6,8,9,10,11\rangle, \langle 5,7,8,9,11\rangle, \langle 5,6,8,9\rangle,$ $ \langle 5,6,7,9\rangle,  \langle 5,6,7,8\rangle, \langle 4,7,9,10\rangle, \langle 4,6,9,11\rangle, \langle 4,6,7\rangle, \langle 4,5,11\rangle, \langle 2,11\rangle \}$.
\end{enumerate}

Hence $\left\{S\in \R(\bigtriangleup) ~|~ \g_{\bigtriangleup}(S)=3\right\}=\{\langle 6,7,8,9,10,11\rangle, \langle 5,7,8,9,11\rangle, \langle 5,6,8,9\rangle,$ $ \langle 5,6,7,9\rangle,  \langle 5,6,7,8\rangle, \langle 4,7,9,10\rangle, \langle 4,6,9,11\rangle, \langle 4,6,7\rangle, \langle 4,5,11\rangle, \langle 2,11\rangle \}$.
\end{example}

Brás-Amorós has computed  the number of semigroups of genus at most $50$ and left us the next conjecture.

\begin{conjecture} \cite{bras-amoros} \label{8}
If $g\in \N$ then   $\alpha (\N, g)\leq \alpha(\N,g+1)$.
\end{conjecture}

 Note that,  by using Algorithm \ref{6}, we can compute the ``first elements'' of the sequence $\left\{\alpha (\bigtriangleup, g)\right\}_{g\in\N}$ and thus we generalize the Amor\'os's conjecture as follows.

\begin{conjecture}\label{9}
If $g\in \N$ then   $\alpha (\bigtriangleup, g)\leq \alpha(\bigtriangleup, g+1)$.
\end{conjecture}


\section{Frobenius problem}\label{S3}
The Frobenius problem consists in finding formulas in terms of the minimal generating set of a numerical semigroup $S$ for $\F_{\N}(S)$ and $g_{\N}(S)$. This problem was discussed  by Frobenius (1849-1917) in his lectures and it was solved  by Sylvester for embedding dimension two (see \cite{sylvester1, sylvester2}). In fact, if $S$ is a numerical semigroup with $\msg (S)=\left\{a,b\right\}$  then $\F(S)=ab-a-b$ and $\g(S)=\frac{(a-1)(b-1)}{2}$. Nowadays, the question  for the embedding dimension is three or more, no explicit formula is known.

Now, we generalize the Frobenius problem in following way: given a numerical semigroup $\bigtriangleup$, to find formulas in terms of the elements in  $\msg(S)$ to compute $\F_{\bigtriangleup}(S)$ and $\g_{\bigtriangleup}(S)$. 

Observe, that this problem is open for embedding dimension two.  Naturally the need arises to find formulas for  $\F_{\bigtriangleup}(\left\langle a,b \right\rangle )$ and $\g_{\bigtriangleup}(\left\langle a,b \right\rangle )$ whether $\{a,b\}\subseteq \bigtriangleup \backslash\{0\}$ such that $\gcd(\left\langle a,b \right\rangle )=1$.

If $S$ is a numerical semigroup, then the Apéry set of $S$ with respect to $n\in S\backslash\{0\}$ is $\mathrm{Ap}(S,n) := \{ s \in S ~|~ s-n \not\in S\}$. It is known (see for instance \cite[Lemma 2.4]{libro} that 
 \[\mathrm{Ap}(S,n) = \{ w(0), w(1), \ldots, w(n-1)\},\]
 where $w(i)$  is the least element in $S$  such that $w(i)\equiv i ~\mod n$, for all $i\in\left\{0,\ldots,n-1\right\}$. In particular, we have that $\#\mathrm{Ap}(S,n) =n$.
Besides, we can conclude that an integer $x$ belongs to $S$ if and only if $x\geq w(x ~\mod n)$ (where $x ~\mod n$ denotes the remainder of the division of $x$ by $n$). This implies that $S=\left\{kn+w ~| ~k\in\N ~\text{and}~ w\in \mathrm{Ap}(S,n)\right\}$ and thus  $\mathrm{Ap}(S,n)\backslash\{0\}\cup \{n\}$ is a system of generators of $S$.

\begin{theorem}\label{10}
Let $S\in \R(\bigtriangleup)$ such that $S\neq \bigtriangleup$, $n\in S\backslash\{0\}$,  $w(i)\in \mathrm{Ap}(\bigtriangleup,n)$ and $w'(i)\in \mathrm{Ap}(S,n)$ for all $i\in\{1,\ldots,n-1\}$. Then there exists $\left(k_1,\ldots,k_{n-1}\right)\in\N^{n-1}$ such that $w'(i)=w(i)+k_in$. 
Moreover,  $\F_{\bigtriangleup}(S)=\max\left\{w(i)+k_in ~|~ k_i\in \N \backslash\{0\} ~ \text{and} ~  i\in\{1,\ldots,n-1\} \right\}-n$ and $\g_{\bigtriangleup}(S)=k_1+\cdots+k_{n-1}$.
\end{theorem}
\begin{proof}
Since $S\in \R(\bigtriangleup)$  we have that $w(i)\leq w'(i)$ for all $i\in\{1,\ldots,n-1\}$. As $w'(i)\equiv w(i) \mod n$ then there exists $k_i\in \N$ such that $w'(i)=w(i)+k_in$. Note that if $k_i=0$ for all $i\in\{1,\ldots,n-1\}$ then $S=\bigtriangleup$.
Hence, there exists some $k_i\neq 0$ with $i\in\{1,\ldots,n-1\}$.

By definition, we have $\F_{\bigtriangleup}(S)\in \bigtriangleup\backslash S$ and $\F_{\bigtriangleup}(S)+n\in S$, then $\F_{\bigtriangleup}(S)+n\in\mathrm{Ap}(S,n)\backslash\{0\}$. Hence, we obtain that $\F_{\bigtriangleup}(S)+n=w(i)+k_in$ for some $i\in\{1,\ldots,n-1\}$ and $k_i\neq 0$.
As a consequence, $\F_{\bigtriangleup}(S)\leq\max\left\{w(i)+k_in ~|~ k_i\in \N \backslash\{0\} ~ \text{and} ~  i\in\{1,\ldots,n-1\} \right\}-n$. On the other hand, if  $k_i\neq 0$ with $i\in\{1,\ldots,n-1\}$, then $w(i)+k_in-n\in\bigtriangleup\backslash S$  and thus $w(i)+k_in-n\leq F_{\bigtriangleup}(S)$. We conclude that $\F_{\bigtriangleup}(S)=\max\left\{w(i)+k_in ~|~ k_i\in \N \backslash\{0\} ~ \text{and} ~  i\in\{1,\ldots,n-1\} \right\}-n$.

It is clear that $x\in \bigtriangleup\backslash S$ if and only if  $w(x ~\mod n)\leq x < w'(x ~\mod n)$. Then $\bigtriangleup\backslash S=\left\{w(i)+t_in ~|~  t_i\in\{0,\ldots, k_i-1\}, ~ k_i\in \N \backslash\{0\}, ~ \text{and} ~  i\in\{1,\ldots,n-1\} \right\}$. Therefore, we get that $\g_{\bigtriangleup}(S)=k_1+\cdots+k_{n-1}$.
\end{proof}
  Let $S$ a numerical semigroup and $n\in S\backslash\{0\}$. Since $\mathrm{Ap}(\N,n) = \{0 = w(0), 1=w(1), \ldots,n-1= w(n-1)\}$ and by Theorem \ref{10} there exists $\left(k_1,\ldots,k_{n-1}\right)\in\N^{n-1}$ such that 
  $\mathrm{Ap}(S ,n) = \{0 = w'(0), 1+k_1n=w'(1), \ldots,n-1+k_{n-1}n= w'(n-1)\}$. 
Whence,
\begin{multline*}
\g_{\N}(S)=k_1+\cdots+k_{n-1}=\\ 
=\frac{1}{n}\left(k_1n+1+\cdots +k_{n-1}n+n-1-(1+\cdots +n-1)\right) =\\ 
=\frac{1}{n}\left(w'(1)+\cdots +w'(n-1)- \frac{n(n-1)}{2}\right).
\end{multline*}
Consequently,
$\g_{\N}(S)=\frac{1}{n}\left(\sum_{w'\in\mathrm{Ap}(S ,n)} w'\right)- \frac{(n-1)}{2}$
 which is the well known formula given by Selmer in \cite{selmer}.

\begin{proposition}\label{11}
Let $S\in \R(\bigtriangleup)$.  Then  $\n_{\bigtriangleup}(S)\leq \g_{\bigtriangleup}(S)\leq  \#\left\{x\in \bigtriangleup\backslash\{0\} ~|~ x\leq \F_{\bigtriangleup}(S) \right\}$.
\end{proposition}
\begin{proof}
If $x\in S$, then  $\F_{\bigtriangleup}(S)-x\not\in S$. Therefore, the map 
\[N_{\bigtriangleup}(S) \rightarrow \bigtriangleup\backslash S, ~  x  \mapsto \F_{\bigtriangleup}(S)-x \]
is injective, which proves that $\n_{\bigtriangleup}(S)\leq \g_{\bigtriangleup}(S)$.  

Clearly, if $x\in \bigtriangleup\backslash S$ then $x\in \bigtriangleup\backslash\{0\}$ and $x\leq \F_{\bigtriangleup}(S)$.  This implies that $\g_{\bigtriangleup}(S)\leq  \#\left\{x\in \bigtriangleup\backslash\{0\} ~|~ x\leq \F_{\bigtriangleup}(S) \right\}$.
\end{proof}

Let $S$ be a numerical semigroup. Then, we have that $N_{\N}(S)=\left\{x\in S ~|~ \F_{\N}(S)-x\in \N \right\}$=$\left\{x\in S ~|~ x< \F_{\N}(S)\right\}$ and the carnality  of the set $\left\{x\in \N\backslash\{0\} ~|~ x\leq \F_{\N}(S)\right\}$ is equal to $\F_{\N}(S)$. From 
Proposition \ref{11}, we can deduce the well known inequalities  
$\#\left\{x\in S ~|~ x < \F_{\N}(S) \right\}\leq  \g_{\N}(S)\leq \F_{\N}(S)$.

\begin{proposition}\label{12}
Let $S\in \R(\bigtriangleup)$.  Then  $n_{\bigtriangleup}(S)+\g_{\bigtriangleup}(S)=\#\left(\bigtriangleup\backslash \left\{x\in S ~|~ \F_{\bigtriangleup}(S)-x\not\in \bigtriangleup\right\}\right)$.
\end{proposition}
\begin{proof}
 Since $N_{\bigtriangleup}(S)$ and $\bigtriangleup\backslash S$ are disjoint sets, then  $n_{\bigtriangleup}(S)+\g_{\bigtriangleup}(S)=$
$\#\left( N_{\bigtriangleup}(S)\cup \bigtriangleup\backslash S\right)=$ $\#\left(\left\{x\in S ~|~ \F_{\bigtriangleup}(S)-x\in \bigtriangleup\right\}\cup \bigtriangleup\backslash S \right)$ $= \#\left(\bigtriangleup\backslash \left\{x\in S ~|~ \F_{\bigtriangleup}(S)-x\not\in \bigtriangleup\right\}\right)$.
\end{proof}

Let $S$ be a numerical semigroup. Then, we have that $N_{\N}(S)=\left\{x\in S ~|~ x< \F_{\N}(S)\right\}$ and 
$\N\backslash \left\{x\in S ~|~ \F_{\N}(S)-x\not\in \N\right\}$ $=\N\backslash \left\{ \F_{\N}(S)+1,\rightarrow \right\}$ $=\left\{0,1,\ldots,\F_{\N}(S)\right\}$.  By applying  the previous proposition, we can obtain the already known equality $\#\left\{x\in S ~|~ x< \F_{\N}(S)\right\}+\g_{\N}(S)=\F_{\N}(S)+1$.

As a consequence of the  Proposition \ref{12}, we obtain the following result.

\begin{corollary}\label{13}
Let $S\in \R(\bigtriangleup)$.  Then  $\g_{\bigtriangleup}(S)+n_{\bigtriangleup}(S)+\overline{n}_{\bigtriangleup}(S) = \#\left\{x\in \bigtriangleup ~|~ x\leq \F_{\bigtriangleup}(S)\right\}$.
\end{corollary}


\section{The pseudo-Frobenius numbers}\label{S4}

Let $S\in \R(\bigtriangleup)$. Our next goal, in this section, is to give an algorithm method to compute the  pseudo-Frobenius numbers of $S$ restricted to $\bigtriangleup$.

\begin{proposition}\label{14}
Let $S\in \R(\bigtriangleup)$.  Then  $\PF_{\bigtriangleup}(S)= \PF_{\N}(S)\cap \bigtriangleup$.
\end{proposition}
\begin{proof}
If $f\in \PF_{\bigtriangleup}(S)$, then $f\in \bigtriangleup\backslash S$ and $f+S\backslash\{0\}\subseteq S$.  Hence $f\in \N\backslash S$  and $f+S\backslash\{0\}\subseteq S$. This implies that $f\in \PF_{\N}(S)\cap \bigtriangleup$. For the other inclusion, if $f\in \PF_{\N}(S)\cap \bigtriangleup$ then $f\in \bigtriangleup\backslash S$ and $f+S\backslash\{0\}\subseteq S$. Whence $f\in \PF_{\bigtriangleup}(S)$.
\end{proof}

From previous proposition we have the following result,  which gives an upper bound for the type of $S$ restricted to $\bigtriangleup$.

\begin{corollary}\label{15}
If $S\in \R(\bigtriangleup)$, then $\t_{\bigtriangleup}(S)\leq \t_{\N}(S)$.
\end{corollary}

Over the set of integers we can define the following relation:  $a\leq_S b$ if $b-a\in S$. Since is a numerical semigroup, it follows that this relation is an order relation (reflexive, transitive and antisymmetric).

From (\cite[Proposition $7$]{froberg}) we deduce the next result, which  gives a formula for the pseudo-Frobenius numbers in terms of the Apéry sets.

\begin{proposition}\label{16} 
Let $S$ be a numerical semigroup and $n\in S\backslash\{0\}$ . Then
\[\PF_{\N}(S) = \left\{w-n ~|~ w\in {\rm Maximales}_{\leq_S} \Ap(S,n)\right\}.\]
\end{proposition}

\begin{remark}\label{r16} 
In  numericalsgps GAP package \cite{numerical}  is given a algorithm (using Proposition \ref{16}) to compute $\PF_{\N}(S)$.  By applying Proposition \ref {14}, we obtain a method for computing $\PF_{\bigtriangleup}(S)$.
\end{remark}
 Indeed be $\bigtriangleup=\left\{0,5,\rightarrow\right\}$ and $S= \bigtriangleup \backslash \{7,8\}$.
\begin{verbatim}
gap> S := NumericalSemigroup(5, 6, 9, 13);
       <Numerical semigroup with 4 generators>
gap> PseudoFrobenius(S);
        [4, 7, 8]
\end{verbatim} 
We get that  $\PF_{\bigtriangleup}(S)= \left\{4, 7, 8\right\} \cap \bigtriangleup=\left\{ 7, 8\right\}$.

As a consequence of Propositions \ref{14} and {16} we obtain the following.

\begin{corollary}\label{17}
If $S\in \R(\bigtriangleup)$, $\left\{f_1,f_2\right\} \subseteq \PF_{\bigtriangleup}(S)$ and $f_1\neq f_2$, then $f_1-f_2\not\in S$.
\end{corollary}

From \cite[Proposition $12$]{JPAA} we deduce the following result, which highlights the role that $\PF_{\N}(S)$ plays in a numerical semigroup.

\begin{lemma}\label{18}
Let S be a numerical semigroup and $x\in \N$. Then $x\not\in S$ if and only if there exists $f\in \PF_{\N}(S)$ such that $f-x\in S$.
\end{lemma}

Next result generalize the previous lemma.

\begin{theorem}\label{19}
Let $S\in \R(\bigtriangleup)$ and $x\in \bigtriangleup$. Then $x\not\in S$ if and only if there exists $f\in \PF_{\bigtriangleup}(S)$ such that $f-x\in S$.
\end{theorem}
\begin{proof}
Suppose that $x\in \bigtriangleup\backslash S$. Then by Lemma \ref{18}, there exists $f\in \PF_{\N}(S)$ such that $f-x\in S$ and thus $f-x\in \bigtriangleup$. Hence, $f=x+(f-x)\in\bigtriangleup$ and so  $f\in \bigtriangleup$. By applying Proposition \ref{14}, we conclude that $f\in \PF_{\bigtriangleup}(S)$.

Conversely, if $f\in \PF_{\bigtriangleup}(S)$ such that $f-x\in S$, as $f=x+(f-x)\not\in S$, then we obtain that $x\not\in S$.
\end{proof}

 Let $S$ be a numerical semigroup. By applying \cite[Theorem $20$]{froberg},  we can deduce that   $\g_{\N}(S)\leq \t_{\N}(S).\#\left\{x\in S ~|~x<\F_{\N}(S)\right\}$.
The following corollary generalize the previous upper bound for the genus of $S$ restricted to $\N$.

\begin{corollary}\label{20}
If $S\in \R(\bigtriangleup)$,  then $\g_{\bigtriangleup}(S)\leq \t_{\bigtriangleup}(S) \left(n_{\bigtriangleup}(S)+\overline{n}_{\bigtriangleup}(S)\right)$.
\end{corollary}
\begin{proof}
 If $x\in \bigtriangleup\backslash S$, by Theorem \ref{19},  there exists $f\in \PF_{\bigtriangleup}(S)$ such that $f-x\in S$. Denote by $f_x=\min\left\{ f\in \PF_{\bigtriangleup}(S)  ~|~ f-x\in S\right\}$.
Then, the map 
\[\bigtriangleup\backslash S \rightarrow  \PF_{\bigtriangleup}(S)\times \left\{x\in S ~|~ x<F_{\bigtriangleup}(S)\right\}, ~  x  \mapsto \left(f_x, f_x-x\right). \]
is injective. Hence, we get  that desired result  \\  $\g_{\bigtriangleup}(S)\leq \#\PF_{\bigtriangleup}(S). \# \left\{x\in S ~|~ x<F_{\bigtriangleup}(S)\right\}=$   $\t_{\bigtriangleup}(S) \left(n_{\bigtriangleup}(S)+\overline{n}_{\bigtriangleup}(S)\right)$.
\end{proof}

H. S. Wilf  in \cite{wilf} conjectured that, if $S$ is a numerical semigroup, $\g_{\N}(S)\leq \left(\e(S)-1\right).\#\left\{x\in S ~|~ x<F_{\N}(S)\right\}$. For some families of numerical semigroups this conjecture is known to be true, but the general case remains unsolved. 

We finished this section making the following generalization of this conjecture: if  $S\in \R(\bigtriangleup)$, then it is true that $\g_{\bigtriangleup}(S)\leq \left(\e(S)-1\right)\left(n_{\bigtriangleup}(S)+\overline{n}_{\bigtriangleup}(S)\right)$?


\section{Irreducibility}\label{S5} 
Using the terminology of  \cite{irreducibles},  a numerical semigroup is irreducible if it can not be expressed as an intersection of two numerical semigroups containing it properly (similarly we defined $\R(\bigtriangleup$)-Irreducibility in [Section $1$]). In \cite{irreducibles} it is proved that $S$ is  irreducible if and only if is maximal  (with respect to set inclusion) in the set $\left\{T\in \R(\N) ~|~ \F_{\N}(T)= F_{\N}(S)\right\}$. From this fact together with the results of \cite{barucci} and \cite{froberg}, we have that the irreducible numerical semigroups gather both symmetric and pseudo-symmetric numerical semigroups. Note that, a numerical semigroup $S$ is symmetric (respectively pseudo-symmetric)  if it is irreducible and $\PF(S)=\left\{\F(S)\right\}$ (respectively $\PF(S)=\left\{\F(S), \frac{\F(S)}{2}\right\}$). Our aim in this section is to generalize these concepts and results.

\begin{theorem}\label{21}
 Let $S\in \R(\bigtriangleup)$. The following conditions are equivalent.
\begin{enumerate}
\item $S$ is $\R(\bigtriangleup)-irreducible$
\item  $S$ is maximal in the set $\left\{T\in \R(\bigtriangleup) ~|~ \F_{\bigtriangleup}(T)= F_{\bigtriangleup}(S)\right\}$.
\item  $S$ is maximal in the set $\left\{T\in \R(\bigtriangleup) ~|~ \F_{\bigtriangleup}(S)\not\in T\right\}$
\end{enumerate}
\end{theorem}
\begin{proof}
$1)~ \textit{implies}~ 2)$ Let $T\in \R(\bigtriangleup)$ such that $S\subseteq T$ and $\F_{\bigtriangleup}(T)= F_{\bigtriangleup}(S)$. By Proposition \ref{2}, we obtain that $S\cup \{F_{\bigtriangleup}(S)\}\in \R(\bigtriangleup)$. Since $\left(S\cup \{F_{\bigtriangleup}(S)\}\right)\cap T=S$ we deduce that $S=T$.

$2)~ \textit{implies}~ 3)$  Let $T\in \R(\bigtriangleup)$ such that $S\subseteq T$ and $\F_{\bigtriangleup}(S)\not\in T$. Applying Proposition \ref {2} repeatedly, we have that $\overline T=T\cup \left\{x\in \bigtriangleup ~|~ x> \F_{\bigtriangleup}(S)\right\}\in \R(\bigtriangleup)$ and $\F_{\bigtriangleup}(\overline T)=\F_{\bigtriangleup}(S)$.  By 2) we conclude that  $S=\overline T$  and so $S=T$.

$3)~ \textit{implies}~ 1)$ Let $T_1$ and $T_2$ be two numerical semigroups that contain S
properly. Then, by 3) $\F_{\bigtriangleup}(S)\in T_1$ and $\F_{\bigtriangleup}(S)\in T_2$. Therefore
 $S\neq T_1\cap T_2$ and so $S$ is $\R(\bigtriangleup)$-irreducible.
\end{proof}

 Let $S\in \R(\bigtriangleup)$. An element $h\in\bigtriangleup\backslash S$ is said to be a special gap of 
$S$ restricted to $\bigtriangleup$ if $S\cup \{h\}$ is a numerical semigroup. We denote by $SG_{\bigtriangleup}(S)$ the set of all special gaps of   $S$ restricted to $\bigtriangleup$.
Observe that  if $S\neq \bigtriangleup$ then $\F_{\bigtriangleup}(S)\in SG_{\bigtriangleup}(S)$.

\begin{theorem}\label{22}
 Let $S\in \R(\bigtriangleup)$ and $S\neq \bigtriangleup$. The following conditions are equivalent.
\begin{enumerate}
\item $S$ is $\R(\bigtriangleup)-irreducible$
\item  $SG_{\bigtriangleup}(S)=\{\F_{\bigtriangleup}(S)\}$.
\item  $\#SG_{\bigtriangleup}(S)=1$.
\end{enumerate}
\end{theorem}
\begin{proof}
$1)~ \textit{implies}~ 2)$ Suppose that $SG_{\bigtriangleup}(S)\neq\{\F_{\bigtriangleup}(S)\}$. This means that there exists $h\in SG_{\bigtriangleup}(S)$ such that $h\neq \F_{\bigtriangleup}(S)$. Hence  $S\cup \{h\}$ and  $S\cup \{\F_{\bigtriangleup}(S)\}$ are two elements in $\R(\bigtriangleup)$ that contain $S$ properly. Then, we get that $\left(S\cup \{h\}\right)\cap  \left(S\cup \F_{\bigtriangleup}(S)\right)=S$, contradicting that $S$ is $\R(\bigtriangleup)$-irreducible.

$2)~ \textit{implies}~ 3)$ Trivial.

$3)~ \textit{implies}~ 1)$ Suppose that $S$ is not  $\R(\bigtriangleup)-irreducible$. From Theorem \ref{21} (2), there exists $T\in \R(\bigtriangleup)$ such that $S\varsubsetneq T$ with $\F_{\bigtriangleup}(T)= F_{\bigtriangleup}(S)$. By Lemma \ref{1}, if $h$ is  the maximum element in $T\backslash S$ then $h\in SG_{\bigtriangleup}(S)$. However $\left\{h, \F_{\bigtriangleup}(S)\right\}\subseteq SG_{\bigtriangleup}(S)$ such that $h\neq \F_{\bigtriangleup}(S)$. This is a contradiction.
\end{proof}

We can see that the previous theorem is a generalization of \cite[Corollary 4.38 ]{libro}. The next result  highlights the relation  between the sets $\PF_{\bigtriangleup}(S)$ and $SG_{\bigtriangleup}(S)$.

\begin{proposition}\label{23}
 If $S\in \R(\bigtriangleup)$, then the following conditions hold:
\begin{enumerate}
\item  $SG_{\bigtriangleup}(S)=\left\{ x\in \PF_{\bigtriangleup}(S) ~|~2x\in S\right\}$;
\item  $SG_{\bigtriangleup}(S)=SG_{\N}(S)\cap \bigtriangleup$.
\end{enumerate}
\end{proposition}
\begin{proof}
$1)$ If $h\in SG_{\bigtriangleup}(S)$ then $h\in \bigtriangleup\backslash S$ and $S\cup \{h\}$ is a numerical semigroup. Whence, $2h\in S$ and for all $s\in S\backslash \{0\}$ we have that $h+s\in S$ and thus $h\in \PF_{\bigtriangleup}(S)$. For the other inclusion, take $h\in \PF_{\bigtriangleup}(S)$, $2h\in S$.
Then, $h\in \bigtriangleup\backslash S$ and $S\cup \{h\}$ is a numerical semigroup and thus $h\in SG_{\bigtriangleup}(S)$.
 
$2)$  It is straightforward to use Proposition \ref{14}.
\end{proof}

Note that if $x\in \PF_{\bigtriangleup}(S)$ and $2x\not\in S$, then  $2x\in \PF_{\bigtriangleup}(S)$.  This  gives us the following result which is alternative characterization of $SG_{\bigtriangleup}(S)$.

\begin{proposition}\label{24}
 If $S\in \R(\bigtriangleup)$, then $SG_{\bigtriangleup}(S)=\left\{ x\in \PF_{\bigtriangleup}(S) ~|~2x\not\in  \PF_{\bigtriangleup}\right\}$.
\end{proposition}

Using Remark \ref{r16} and Proposition \ref{24} we have an algorithm to compute the set $SG_{\bigtriangleup}(S)$.	

\begin{theorem}\label{25}
 Let $S\in \R(\bigtriangleup)$. Then $S$ is $\R(\bigtriangleup)$-irreducible if and only if   $\PF_{\bigtriangleup}(S) =\left\{\F_{\bigtriangleup}(S)\right\}$ or $\PF_{\bigtriangleup}(S) =\left\{\F_{\bigtriangleup}(S), \frac{\F_{\bigtriangleup}(S)}{2}\right\}$.
\end{theorem}
\begin{proof}
$Necessity$. If $S$ is $\R(\bigtriangleup)$-irreducible, then by Theorem \ref{22} we have that $SG_{\bigtriangleup}(S)=\{\F_{\bigtriangleup}(S)\}$. By applying Propositions \ref{23} and  \ref{24} we obtain that $SG_{\bigtriangleup}(S)=\left\{ x\in \PF_{\bigtriangleup}(S) ~|~2x\in S\right\}$=$\left\{ x\in \PF_{\bigtriangleup}(S) ~|~2x\not\in  \PF_{\bigtriangleup}(S)\right\}=\{\F_{\bigtriangleup}(S)\}$ and thus $\PF_{\bigtriangleup}(S) =\left\{\F_{\bigtriangleup}(S)\right\}$ or $\PF_{\bigtriangleup}(S) =\left\{\F_{\bigtriangleup}(S), \frac{\F_{\bigtriangleup}(S)}{2}\right\}$.

$Sufficiency$. If  $\PF_{\bigtriangleup}(S) =\left\{\F_{\bigtriangleup}(S)\right\}$ or $\PF_{\bigtriangleup}(S) =\left\{\F_{\bigtriangleup}(S), \frac{\F_{\bigtriangleup}(S)}{2}\right\}$, then by  Propositions \ref{23} and \ref{24} we have that $SG_{\bigtriangleup}(S)=\{\F_{\bigtriangleup}(S)\}$.
Hence, applying Theorem \ref{22} we obtain that  $S$ is $\R(\bigtriangleup)$-irreducible.
\end{proof}

 If $S\in \R(\bigtriangleup)$ and  $\PF_{\bigtriangleup}(S) =\left\{\F_{\bigtriangleup}(S)\right\}$
(respectively $\PF_{\bigtriangleup}(S) =\left\{\F_{\bigtriangleup}(S), \frac{\F_{\bigtriangleup}(S)}{2}\right\}$)  then we say that  $S$ is a numerical semigroup $\R(\bigtriangleup)$-symmetric (respectively $\R(\bigtriangleup)$-pseudo-symmetric).

As a consequence of Theorem \ref{25},  we have that the $\R(\bigtriangleup)$-irreducible numerical semigroups gather both $\R(\bigtriangleup)$-symmetric and $\R(\bigtriangleup)$-pseudo-symmetric numerical semigroups. 

\begin{proposition}\label{26}
 Let $S\in \R(\bigtriangleup)$. Then $S$ is $\R(\bigtriangleup)$-symmetric if and only if $\g_{\bigtriangleup}(S)=\n_{\bigtriangleup}(S)$.
\end{proposition}

\begin{proof}
$Necessity$. By Proposition \ref{11}, we know that $\g_{\bigtriangleup}(S)\geq \n_{\bigtriangleup}(S)$. On the other hand, if $S$ is $\R(\bigtriangleup)$-symmetric, then  $\PF_{\bigtriangleup}(S) =\left\{\F_{\bigtriangleup}(S)\right\}$ and  applying  Theorem \ref{19}, the map 
\[\bigtriangleup\backslash S \rightarrow N_{\bigtriangleup}(S), ~  x  \mapsto \F_{\bigtriangleup}(S)-x \]
is injective, which proves that $\g_{\bigtriangleup}(S)\leq \n_{\bigtriangleup}(S)$.  Consequently $\g_{\bigtriangleup}(S)= \n_{\bigtriangleup}(S)$. 
	
$Sufficiency$. If $\g_{\bigtriangleup}(S)=\n_{\bigtriangleup}(S)$, then  the map 
\[N_{\bigtriangleup}(S)  \rightarrow \bigtriangleup\backslash S, ~  s  \mapsto \F_{\bigtriangleup}(S)-s \] is bijective and thus $\bigtriangleup\backslash S= \left\{\F_{\bigtriangleup}(S)-s ~| ~ s\in N_{\bigtriangleup}(S) \right\}$. By using Corollary \ref{17}, we deduce that $\PF_{\bigtriangleup}(S) =\left\{\F_{\bigtriangleup}(S)\right\}$. Hence  $S$ is $\R(\bigtriangleup)$-symmetric.
\end{proof}

Note that  $n_{\N}(S)+\g_{\N}(S)=\F_{\N}(S)+1$. From Proposition \ref{26}, we deduce that  a numerical semigroup $S$ is  $\R(\N)$-symmetric  if and only if $\g_{\N}(S)=\frac{\F_{\N}(S)+1}{2}$. This result already appears  in \cite[Corollary 4.5 (1)]{libro}.

\begin{lemma}\label{27}
 Let $S\in \R(\bigtriangleup)$ with $S$ being a $\R(\bigtriangleup)$-pseudo-symmetric and $x\in\bigtriangleup\backslash S$  with $x\neq \frac{\F_{\bigtriangleup}(S)}{2}$. Then $\F_{\bigtriangleup}(S)-x\in S$.
\end{lemma}
\begin{proof}
If $S$ is $\R(\bigtriangleup)$-pseudo-symmetric, then $\PF_{\bigtriangleup}(S) =\left\{\F_{\bigtriangleup}(S), \frac{\F_{\bigtriangleup}(S)}{2}\right\}$.  By Theorem \ref{19},  for $x\in \bigtriangleup\backslash S$ we obtain   $\F_{\bigtriangleup}(S)-x\in S$ or $\frac{\F_{\bigtriangleup}(S)}{2}-x\in S$.
If  $\frac{\F_{\bigtriangleup}(S)}{2}-x\in S$, then  $\frac{\F_{\bigtriangleup}(S)}{2}-x\in S\backslash \{0\}$ and by applying that $\frac{\F_{\bigtriangleup}(S)}{2}\in \PF_{\bigtriangleup}(S)$ 
we obtain that $\frac{\F_{\bigtriangleup}(S)}{2}+\frac{\F_{\bigtriangleup}(S)}{2}-x\in S$.
Hence $\F_{\bigtriangleup}(S)-x\in S$.
\end{proof}

\begin{proposition}\label{28}
 Let $S\in \R(\bigtriangleup)$. Then $S$ is $\R(\bigtriangleup)$-pseudo-symmetric if and only if $\g_{\bigtriangleup}(S)=\n_{\bigtriangleup}(S)+1$ and $\frac{\F_{\bigtriangleup}(S)}{2}\in \bigtriangleup$.
\end{proposition}

\begin{proof}
  If $S$ is $\R(\bigtriangleup)$-pseudo-symmetric, by applying Propositions \ref {11} and \ref {26}, then we obtain that 
$\g_{\bigtriangleup}(S)\geq \n_{\bigtriangleup}(S)+1$. From Lemma \ref {27},  the map 

\[(\bigtriangleup\backslash S) \backslash \{\frac{\F_{\bigtriangleup}(S)}{2}\} \rightarrow N_{\bigtriangleup}(S), ~  ~  x  \mapsto \F_{\bigtriangleup}(S)-x\]

  is injective and thus $\g_{\bigtriangleup}(S)-1\leq \n_{\bigtriangleup}(S)$. Hence we get an equality.

Conversely, If  $\g_{\bigtriangleup}(S)=\n_{\bigtriangleup}(S)+1$  and $\frac{\F_{\bigtriangleup}(S)}{2}\in \bigtriangleup$. The map 
\[N_{\bigtriangleup}(S) \rightarrow  (\bigtriangleup\backslash S) \backslash \{\frac{\F_{\bigtriangleup}(S)}{2}\}, ~  ~  x  \mapsto \F_{\bigtriangleup}(S)-x\]

 is bijective and thus $\bigtriangleup\backslash S =\left\{ \F_{\bigtriangleup}(S)-x ~| ~ x\in N_{\bigtriangleup}(S)\right\} \cup \left\{\frac{\F_{\bigtriangleup}(S)}{2}\right\}$. By Corollary \ref {17}, we deduce that
$\PF_{\bigtriangleup}(S) =\left\{\F_{\bigtriangleup}(S), \frac{\F_{\bigtriangleup}(S)}{2}\right\}$. Consequently, $S$ is $\R(\bigtriangleup)$-pseudo-symmetric.
\end{proof}

Since $\g_{\N}(S)+\n_{\N}(S)=\F_\N(S)+1$, then, by previous proposition,  we have that $S$  is $\R(\N)$-pseudo-symmetric  if and only if  $\g_{\N}(S)=\frac{\F_\N(S)+2}{2}$ and  $\frac{\F_\N(S)}{2}\in\N$. Note that 
 $\frac{\F_{\N}(S)}{2}\in \N$ if and only if  $\F_{\N}(S)$ is even and so this statement is guaranteed because  $\g_{\N}(S)=\frac{\F_\N(S)+2}{2}$. From this we get the result of \cite[Corollary 4.5 (2)]{libro}, which states that 
$S$ is $\R(\N)$-pseudo-symmetric if and only if $\g_{\N}(S)=\frac{\F_\N(S)+2}{2}$.
Observe that in general the condition, given in Proposition \ref{28}, $\frac{\F_{\bigtriangleup}(S)}{2}\in \bigtriangleup$ is not superfluous as we will see in next example.

\begin{example}\label{30}
 Let $\bigtriangleup=\left\{0,5,\rightarrow\right\}$ and $S= \bigtriangleup \backslash \{7,8\}$. Then we have that $\g_{\bigtriangleup}(S)=2$, $\n_{\bigtriangleup}(S)=1$ and $\PF_{\bigtriangleup}(S) =\left\{7,8\right\}$. Therefore in this case
 $\g_{\bigtriangleup}(S)=\n_{\bigtriangleup}(S)+1$ and $S$ is not  $\R(\bigtriangleup)$-pseudo-symmetric.
\end{example}



\begin{thebibliography}{99}

\bibitem{apery} R. Ap\'ery,  Sur les branches superlin\'eaires  de courbes alg\'ebriques,  C. R. Acad. Sci. Paris,  222, (1946), 1198-2000.

\bibitem{barucci} V. Barucci, V. and D. E. Dobbs and M. Fontana, \emph{Maximality Properties in Numerical Semigroups and Applications to One-Dimensional Analytically Irreducible Local Domains}. Memoirs of the Amer. Math. Soc. 598, Amer. Math. Soc.  Providence, RI, (1997).

\bibitem{bras} M. Bras-Amorós, Bounds on the number numerical semigroups of a given genus, Journal of Pure Applied Algebra 213 (2008), 997-1001.

\bibitem{bras-amoros} M. Bras-Amorós, Fibonacci-like behavior of the number of numerical semigroup of a given genus, Semigroup Forum, 76, (2008), 379-384.

\bibitem{blanco} V. Blanco and J. C.  Rosales, The set of numerical semigroups of a given genus, Semigroup Forum   85 (2012), 255-267.

\bibitem{delgado} M. Delgado, On a question  of Eliahou and a conjecture of Wilf, Mathem. Zeitschrift 288 (2018) 595-627.

 \bibitem{numerical} M. Delgado, P.A. Garc{\'i}a-S{\'a}nchez, and J. Morais, ``numericalsgps'': a {\sf {g}{a}{p}} package on numerical semigroups,\\
\verb+(http://www.gap-system.org/Packages/numericalsgps.html)+.

\bibitem{dobbs} D. Dobbs and G. Matthews,  On a question of Wilf Concerning numerical semigroups, Focus on Commutative Rings Research, Nova  Sci. Publi., New York, 193-202 (2006).

\bibitem{eliahou} S.  Eliahou,  Wilf’s  conjecture  and  Macaulay’s  theorem,  Journal European Math. Soc. 20 (2018), 2105-2129.

\bibitem{elizalde} S. Elizalde, Improved bounds on the number numerical semigroups of a given genus, Journal of Pure Applied Algebra 214 (2010), 1862-1873.

\bibitem{froberg}R. Fr\"{o}berg, C. Gottlieb and R. H\"{a}ggkvist, On  numerical semigroups, Semigroup Forum 35 (1987), 63-83. 

\bibitem{gap} The GAP Group, GAP-Groups, Algorithms and Programming,\\
\verb+(http://www.gap-system.org.)+

\bibitem{kaplan}  N. Kaplan, Counting numerical semigroups by genus and some cases of a question of Wilf, Journal of Pure Applied Algebra 216 (2012), 1016-1032.

\bibitem{alfonsin} J. L. Ramirez Alfons\'{\i}n, \textquotedblleft The Diophantine Frobenius Problem \textquotedblright, Oxford University Press, London (2005).

 \bibitem{Rvariedades} A. M. Robles-Pérez and J. C. Rosales,  Frobenius restricted varieties in numerical semigroups, Semigroup Forum (2018) 97:478–492.

\bibitem{JPAA} J. C. Rosales, M. B. Branco, Numerical semigroups that can be expressed as an intersection of a symmetric numerical semigroups, Journal of Pure Applied Algebra 171 (2002), 303-314.

\bibitem{irreducibles} J. C. Rosales, M. B. Branco, Irreducible numerical semigroups, Pacific  Journal Math. 209 (2003), 131-143. 

\bibitem{libro} J. C. Rosales and P. A. Garc\'{\i}a-S\'{a}nchez, \emph{Numerical semigroups}. Developments in Mathematics, vol.\textbf{20}, Springer, New York, (2009).


\bibitem{samartano} A. Sammartano, Numerical semigroups with large embedding dimension satisfy Wilfs conjecture,  Semigroup Forum,  85 (2012),  439–447.


\bibitem{selmer} E. S. Selmer, On linear diophantine problem of Frobenius, J. Reine Angew. Math., {\bf  293/294}, 1-17, (1977).

\bibitem{sylvester1} J. J. Sylvester, Excursus on rational fractions and partitions, American Journal Math. 5 (1882). 119-135.

\bibitem{sylvester2} J. J. Sylvester, Mathematical questions with their solutions, Educational Times, vol. 41, pg. 21, Francis HodInvited speaker, London (1884).

\bibitem{wilf} H. S. Wilf, Circle-of-lights algorithm for money changing problem, Am. Math. Monthly 85 (1978), 562-565.

\bibitem{zhao} Y. Zhao, Constructing numerical semigroups of a given genus, Semigroup Forum   80 (2009), 242-254.

\bibitem{zhai} A. Zhai, Fibonacci-like growth of the number of numerical semigroup with a given genus, Semigroup Forum, 86, (2013), 634-662.

\end{thebibliography}
\end{document}